\documentclass{amsart}
\usepackage[utf8]{inputenc}
\usepackage[english]{babel}
\usepackage{amsmath}
\usepackage{amssymb}
\usepackage{amsthm}
\usepackage{commath}
\usepackage{mathtools}
\usepackage{hyperref}
\usepackage{tikz}
\usepackage{tikz-cd}
\usepackage{quiver}
\usepackage{bm}

\DeclareMathOperator{\Gal}{Gal}

\DeclareMathOperator{\Gr}{Gr}
\DeclareMathOperator{\Mat}{Mat}

\DeclareMathOperator{\ZP}{ZP}
\DeclareMathOperator{\Lie}{Lie}
\DeclareMathOperator{\Norm}{Norm}
\DeclareMathOperator{\st}{\; | \;}

\newcommand{\N}{\mathbb{N}}

\newcommand{\Z}{\mathbb{Z}}
\renewcommand{\H}{\mathbb{H}}
\newcommand{\Q}{\mathbb{Q}}
\newcommand{\R}{\mathbb{R}}
\newcommand{\CC}{\mathbb{C}}

\newcommand{\mcal}[1]{\mathcal{#1}}
\newcommand{\Qbar}{\overline{\Q}}
\newcommand{\Gm}{\mathbb{G}_\mathrm{m}}
\newcommand{\Ga}{\mathbb{G}_\mathrm{a}}
\newcommand{\Sp}{\mathrm{Sp}}
\newcommand{\GSp}{\mathrm{GSp}}
\newcommand{\Spec}{\mathrm{Spec}\,}
\newcommand{\dual}{\vee}
\newcommand{\id}{\mathrm{id}}
\newcommand{\Zar}{\mathrm{Zar}}
\newcommand{\unif}{\mathrm{unif}}
\newcommand{\ws}{\mathrm{ws}}

\newcommand{\sab}{\mathrm{sab}}
\newcommand{\fib}{\mathrm{fib}}
\newcommand{\an}{\mathrm{an}}

\newcommand{\vect}[1]{\underline{#1}}
\newcommand{\combine}{\circledast}

\newcommand\restr[2]{#1 \raisebox{-.5ex}{$|$}_{#2}}

\theoremstyle{plain}
\newtheorem{thm}{Theorem}[section]
\newtheorem{prop}[thm]{Proposition}
\newtheorem{conj}[thm]{Conjecture}
\newtheorem{lemma}[thm]{Lemma}
\newtheorem{coroll}[thm]{Corollary}

\newtheorem*{thm*}{Theorem}

\theoremstyle{definition}
\newtheorem{defn}[thm]{Definition}
\newtheorem*{defn*}{Definition}

\newtheorem{example}[thm]{Example}

\theoremstyle{remark}

\newtheorem{remark}[thm]{Remark}

\title{On the Zilber-Pink conjecture for complex semiabelian varieties}
\author[G. A. Dill]{Gabriel A. Dill}
\address[G. A. Dill]{Institut de Math\'ematiques, Universit\'e de Neuch\^atel, Rue Emile-Argand 11, 2000 Neuch\^atel, Switzerland}
\email{gabriel.dill@unine.ch}
\author[N. Ottolini]{Nicola Ottolini}
\address[N. Ottolini]{Institut de Math\'ematiques, Universit\'e de Neuch\^atel, Rue Emile-Argand 11, 2000 Neuch\^atel, Switzerland}
\email{nicola.ottolini@unine.ch}
\email{nicolaotto@outlook.it}
\date{\today}

\begin{document}
\begin{abstract}
We prove that the Zilber-Pink conjecture for semiabelian varieties over $\mathbb{C}$ reduces to the Zilber-Pink conjecture for semiabelian varieties over $\overline{\mathbb{Q}}$. 
In the proof, we use a structure theorem for weakly optimal subvarieties of subvarieties of certain universal families of semiabelian varieties, which follows from Ax-Schanuel.
As a side product, we establish which analytic homomorphisms between complex semiabelian varieties are algebraic, a result which may be well-known to experts, but which we were unable to locate in the literature.  This work was done independently of the recent works by Levent Alp\"oge, his yet-anonymous collaborator, Claude, and OpenAI.
\end{abstract}
\maketitle

\tableofcontents

Recent events have motivated us to upload this preprint in its current form. A more polished version is to follow.

\section{Introduction}

We will assume throughout that, unless otherwise specified, all varieties are irreducible and defined over a field $K$ that is algebraically closed and of characteristic zero. 
Subvarieties are always closed in the ambient variety.

Let $G$ be a semiabelian variety of dimension $t+g$ and toric rank $t$ defined over $K$, i.e. there exists an abelian variety $A$ of dimension $g$ and a short exact sequence $\Gm^t \to G \to A$, all defined over $K$.

Versions of the following conjecture have been put forward by Zilber \cite{Zilber2002} (for semiabelian varieties), by Pink \cite{Pink2005} (for mixed Shimura varieties), and by Bombieri, Masser, and Zannier \cite{BombieriMasserZannier2007} (for powers of $\mathbb{G}_m$). It is the heart of the field of unlikely intersections, which originates from work of Bombieri, Masser, and Zannier \cite{BombieriMasserZannier1999}.

\begin{conj}\label{conj:zp-density}
Suppose that $V$ is a subvariety of $G$ that is not contained in any proper algebraic subgroup of $G$. Then $V \cap G^{[\dim V +1]}$ is not Zariski dense in $V$, where $G^{[\dim V + 1]}$ denotes the union of all algebraic subgroups of $G$ of codimension $\geq \dim V + 1$.
\end{conj}

For progress toward this conjecture, by human as well as other beings, see \cite{BombieriMasserZannier1999, Viada03, ViadaRemond03, Maurin08, BombieriMasserZannier08, Maurin11, HabeggerPila16, BarroeroDillComplex, BarroeroKuehneSchmidt2023, BarroeroDillCategories, OpenAI_AbelianZP, BarroeroDillKuehne26, Hexagon}. A more comprehensive report on the history and various formulations of the conjecture can be found in \cite{ZannierBook} and \cite{PilaBook}.

While we were finishing this manuscript, Alp\"oge announced an effective proof of the Zilber-Pink conjecture for mixed Shimura varieties, obtained in collaboration with a yet-anonymous collaborator and using Claude, but without publishing a proof.
Some days later, also OpenAI announced and published a proof \cite{OpenAI_MixedZP} of the same statement (including a Lean formalization). While the Zilber-Pink conjecture for semiabelian varieties has been shown to follow from the Zilber-Pink conjecture for connected mixed Shimura varieties (see \cite[Theorem 7.12]{GuHuang24}), our main result allows to deduce the Zilber-Pink conjecture for semiabelian varieties over $\CC$ directly from the Zilber-Pink conjecture for semiabelian varieties over $\Qbar$ without having to invoke the full strength of the Zilber-Pink conjecture for connected mixed Shimura varieties.

To formulate our main result, we need the notions of defect and of optimality: the defect $\delta(W)$ of a subvariety $W$ of $G$ is the difference in dimension between $W$ and the smallest algebraic subgroup of $G$ that contains $W$ (equivalently: the smallest torsion coset, i.e. translate of a semiabelian subvariety by a torsion point). A subvariety $W \subseteq V$ is called \emph{optimal} for $V$ in $G$ if for every subvariety $U \subseteq V$ such that $W \subsetneq U$, we have $\delta(U) > \delta(W)$.

It turns out that Conjecture \ref{conj:zp-density} (for all semiabelian varieties $G$) is equivalent to the following conjecture (for all semiabelian varieties $G$); for a proof, see \cite[Theorem 9.3 and Section 12]{BarroeroDillCategories}.

\begin{conj}\label{conj:zp-optimality}
Suppose that $V$ is a subvariety of $G$. Then $V$ has at most finitely many optimal subvarieties.
\end{conj}

Similarly as in \cite{BarroeroDillComplex}, for an integer $m \geq 0$, we say that $\ZP(G, m)$ holds if Conjecture \ref{conj:zp-optimality} holds for all subvarieties of $G$ of dimension smaller or equal to $m$. The goal of this article is to prove the following theorem, which is a semiabelian analogue of \cite[Theorem 1.5]{BarroeroDillComplex}.

\begin{thm}\label{thm:mainthm}
Let $G$ be a semiabelian variety over $K$ and let $m$ and $d$ be non-negative integers. Assume that $\ZP(T,m)$ holds for every semiabelian variety $T$ over $\Qbar$ such that there exist semiabelian subvarieties $H' \subseteq H$ of $G^2$ and a field embedding $\Qbar \hookrightarrow K$ such that $T_K$ is isogenous to $H/H'$. Then $\ZP(G,m)$ holds.
\end{thm}

This result combined with \cite[Theorem 1.1]{BarroeroKuehneSchmidt2023} immediately yields the following corollaries:

\begin{coroll}
Let $G$ be a semiabelian variety over $K$. Then $\ZP(G,1)$ holds.
\end{coroll}

The basic proof strategy is the same as in the abelian case: we see our semiabelian variety as the geometric generic fiber of some subfamily of a universal family and spread out the subvariety to a subvariety of that universal family. To this spread-out subvariety, we then apply a structure theorem in the universal family. However, a new obstacle that had to be overcome is the fact that not all special subvarieties of the universal family are (up to finite surjective base change) translates of subgroup schemes by torsion sections -- in particular, one has to deal with the so-called \emph{Ribet (multi-)sections}. This necessitates dealing with arbitrary translates instead of torsion translates, for which we use some notions and results from \cite{BarroeroDillCategories2}. This is also the reason why the hypothesis in Theorem \ref{thm:mainthm} has to be assumed for $G^2$ instead of $G$.

Furthermore, we show how to deduce the above-mentioned structure theorem (Theorem \ref{thm:structure-theorem} in our article) from Ax-Schanuel for variations of mixed Hodge structures, which has been proved independently by Gao and Klingler \cite{GaoKlingler} as well as by Chiu \cite{Chiu}. Baldi and Urbanik proved a similar statement \cite[Theorem 7.1]{BaldiUrbanik}; however, in our terminology, they considered only the maximal weakly atypical subvarieties instead of all weakly optimal subvarieties. We give a direct deduction from Ax-Schanuel, following \cite[proof of Theorem 8.2]{Gao20} without relying on \cite[Theorem 7.1]{BaldiUrbanik}. In the terminology of \cite{BarroeroDillCategories}, our Theorem \ref{thm:structure-theorem} implies that the category of connected mixed Shimura varieties over $\Qbar$ is very distinguished (cf. \cite[proof of Theorem 9.6]{BarroeroDillCategories}). Therefore, \cite[Theorem 10.7]{BarroeroDillCategories} can be applied to deduce that the Zilber-Pink conjecture for connected mixed Shimura varieties over $\CC$ follows from the Zilber-Pink conjecture for connected mixed Shimura varieties over $\Qbar$.

What we need to know about weakly special subvarieties of our universal family of semiabelian varieties is summarized in Proposition \ref{prop:weakly-special-dichotomy}, which may also be of independent interest. 
In its proof, we use a characterization of which analytic homomorphisms between the analytifications of semiabelian varieties over $\CC$ are algebraic, which we prove in Proposition \ref{prop:analytic_vs_algebraic} -- this may be well-known to experts, but we have been unable to locate a proof in the literature.

\section{Moduli space of semiabelian varieties and modular map}
Let $\mathbb{A}_{g}$ be the moduli space of principally polarized abelian varieties of dimension $g$ and symplectic level $l$ structure, with $l \geq 3$ fixed, let $\mathcal{A}_g \to \mathbb{A}_g$ the universal abelian variety with dual $\mathcal{A}^{\dual}_g \to \mathbb{A}_g$.
Recall that $\mathbb{A}_g$ is a fine moduli space, and that by definition of the dual abelian variety, one can construct the universal Poincaré torsor $\mathcal{P}^{\times}_g \to \mathcal{A}_g \times_{\mathbb{A}_g} \mathcal{A}_g^{\dual}$.
This Poincaré torsor is a family of semiabelian varieties of toric rank 1 over $\mathcal{A}_g$, parametrized by $\mathcal{A}_g^{\dual}$. 
It turns out that this is actually a universal family.

We will write from now on $(\mathcal{A}_g^{\dual})^{[t]}$ to mean the $t$-th fibered power of $\mathcal{A}_g^\dual$ over $\mathbb{A}_g$. 
We define $\mathcal{P}^{\times}_{g, t}$ as the pullback
\[\begin{tikzcd}
	{\mathcal{P}^{\times}_{g, t}} & {(\mathcal{P}^{\times}_g)^{\times_{\mathbb{A}_g} t}} \\
	{\mathcal{A}_g \times_{\mathbb{A}_g} (\mathcal{A}_g^{\dual})^{[t]}} & {(\mathcal{A}_g \times_{\mathbb{A}_g} \mathcal{A}_g^{\dual})^{\times_{\mathbb{A}_g} t}}
	\arrow[from=1-1, to=1-2]
	\arrow[from=1-1, to=2-1]
	\arrow["\lrcorner"{anchor=center, pos=0.125}, draw=none, from=1-1, to=2-2]
	\arrow[from=1-2, to=2-2]
	\arrow["{(\Delta_{\mathcal{A}_g}, \id)}"', from=2-1, to=2-2]
\end{tikzcd}\]
It turns out, again, that $\pi_{g,t}: \mathcal{P}^\times_{g, t} \to (\mathcal{A}_g^\dual)^{[t]}$ is the universal semiabelian variety with toric rank $t$ over the moduli space.

\begin{thm}\label{thm:universal-family}
Let $K$ be an algebraically closed field of characteristic zero, let $g$ and $t$ be non-negative integers, and let $G$ be a semiabelian variety of dimension $g+t$ and toric rank $t$.
Then, there exists a subvariety $S \subseteq (\mathcal{A}_g^\dual)^{[t]}$ defined over $\Qbar$ and a field embedding $\overline{\Qbar(S)} \hookrightarrow K$ such that, if $G_0$ is the geometric generic fiber of $\restr{\mathcal{P}^\times_{g, t}}{\mathcal{A}_g \times_{\mathbb{A}_g} S}$, then $G$ is isogenous to $(G_0)_K$.
    
\end{thm}

\begin{proof}
Let $A$ denote the abelian quotient of $G$. Then $A$ is isogenous to some principally polarized abelian variety $A_1$ over $K$. By \cite[Lemma 2]{Kuehne20}, there exists a semiabelian variety $G_1$ with abelian quotient $A_1$ such that $G_1$ is isogenous to $G$. Endowing $A_1$ with some symplectic level $l$ structure, we find that there exists some point $s_0 \in \mathbb{A}_g(K)$ such that $A_1$ is isomorphic to $(\mathcal{A}_g)_{s_0}$. Using the Weil-Barsotti formula (see \cite[Chapter VII, Section 16, Theorem 6]{SerreBook1988}, \cite[Section III.18]{Oort1966}, or the appendix to \cite{Moret-Bailly1981}), we then find some point $s = (s_1, \hdots, s_t) \in (\mathcal{A}_g^\dual)_s^{t}(K)$ such that $G_1$ is isomorphic to $(\mathcal{P}^\times_{g, t})_{s}$.

Let $\eta$ denote the image of $s$ in the $\Qbar$-variety $(\mathcal{A}_g^\dual)^{[t]}$, then $\eta$ is a (not necessarily closed) point. We set $S \subseteq (\mathcal{A}_g^\dual)^{[t]}$ equal to the Zariski closure of $\eta$. By the above, there is a field embedding $\Qbar(S) \hookrightarrow K$ and an isomorphism between $G_1$ and $(\mathcal{P}^\times_{g, t})_{\eta,K}$. Since $K$ is algebraically closed, this field embedding extends to a field embedding $\overline{\Qbar(S)} \hookrightarrow K$. Setting $G_0$ equal to the base change of $(\mathcal{P}^\times_{g, t})_{\eta}$ to $\overline{\Qbar(S)}$, we deduce the theorem.
\end{proof}

\section{Analytic and algebraic maps between semiabelian varieties}
The aim of this section is to establish a criterion for an analytic group homomorphism between the analytifications of two semiabelian varieties $G_1$ and $G_2$ to be algebraic.
Although the result itself may already be known to the experts, we were unable to find it mentioned in the literature.
We are thus dedicating a section to it, although short, as it may be of independent interest with respect to the rest of this paper.

\begin{prop}\label{prop:analytic_vs_algebraic}
    Let $G_1$ and $G_2$ be semiabelian varieties defined over $\CC$, with abelian quotients $A_1$ and $A_2$ and maximal toric subgroups $T_1$ and $T_2$ respectively, and let $f:G_1^{\an} \to G_2^{\an}$ be a holomorphic group homomorphism.
    Further assume that $f(T_1^{\an}) \subseteq T_2^{\an}$.
    Then $f$ is the analytification of an algebraic morphism $f:G_1 \to G_2$.
\end{prop}

We remark that the assumption $f(T_1^{\an}) \subseteq T_2^{\an}$ is needed: indeed, there are analytic non-algebraic group homomorphisms from $\Gm^{\an}$ to the analytification of any elliptic curve, see \cite[Chapter 5]{NoguchiWinkelmann}.

The special case in which $A_1 = A_2$, $T_1 = T_2$, and $f$ restricts to the identity on $T_1$ and projects to the identity on $A_1$ follows from the fullness of the functor in \cite[Lemma 10.1.3.3]{DeligneHodgeIII}.

\begin{proof}
    Let $f_T:T_1^{\an} \to T_2^{\an}$ be the restriction of $f$ to $T_1^{\an}$.
    Moreover, since $f(T_1^{\an}) \subseteq T_2^{\an}$, $f$ induces an analytic homomorphism $\bar{f}:A_1^{\an} \to A_2^{\an}$.
    Since it is a map between abelian varieties, $\bar{f}$ is actually algebraic (see for example \cite[Theorem 5.1.42]{NoguchiWinkelmann}).
    We claim that $f_T$ is also algebraic. 
    It is enough to show that it is algebraic after composing with every character of $T_2$.
    This now follows from \cite[Theorem 5.1.43]{NoguchiWinkelmann}.

    Consider now the graph $F$ of $f$ inside $G_1^{\an} \times G_2^{\an}$.
    By hypothesis, it is an analytic subgroup, and to conclude that $f$ is algebraic, it is enough to show that $F$ is actually algebraic.
    Let now $Z$ be the graph of $f_T$. Then $Z$ is again a subgroup, it is contained in $F$, and is algebraic, as $f_T$ is an algebraic function. We write $p_Z: G_1 \times G_2 \to (G_1 \times G_2)/Z$ for the (algebraic) quotient morphism.
    It is enough to show that $F/Z^{\an}$ is algebraic in
    \[((G_1 \times G_2)/Z)^{\an} = (G_1^{\an} \times G_2^{\an})/Z^{\an}\]
    since then $F = p_Z^{-1}(F/Z^{\an})$.

    Observe that $f$ induces an analytic map $(\id, f): G_1^{\an} \to G_1^{\an} \times G_2^{\an}$, and, by definition, $F$ is the image of this map.
    Composing $(\id, f)$ with $p_Z$ leads to a morphism $h: G_1^{\an} \to (G_1^{\an} \times G_2^{\an})/Z^{\an}$, of which $F/Z^{\an}$ is the image.
    Now, $Z^{\an}$ is by construction the image via $(\id, f)$ of $T^\an_1$, in particular, $T^\an_1$ is contained in the kernel of $h$.
    So, $h$ induces an analytic morphism $\bar{h}: A_1^{\an} \to (G_1^{\an} \times G_2^{\an})/Z^{\an}$.
    It follows from \cite[Theorem 5.1.42]{NoguchiWinkelmann} that $\bar{h}$, and so also its image $F/Z^{\an}$, is actually algebraic.
\end{proof}

We provide also an alternative sketch of proof that has been suggested to us by DeepSeek running inside Open Math OS.

\begin{proof}
    Like in the previous proof, let $f_T:T_1 \to T_2$ be the restriction of $f$ to $T_1$ and let $\bar{f}:A_1 \to A_2$ be the projection of $f$ onto the abelian part.
    Both $f_T$ and $\bar{f}$ are algebraic, as before.
    The idea of the proof is to use the equivalence of categories proven in \cite[Lemma 10.1.3.3]{DeligneHodgeIII}, split the morphism $f$ into the composition of three morphisms, all of which we show to be algebraic, passing through some auxiliary semiabelian varieties.

    By \cite[Lemma 10.1.3.3]{DeligneHodgeIII}, the two bifunctors $\operatorname{Ext}_{\mathrm{alg}}( \cdot , \cdot)$ and $\operatorname{Ext}_{\an}( \cdot , \cdot)$, restricted to $\mathrm{AbVar}^\mathrm{op} \times \mathrm{Tori}$, are naturally equivalent.
    Given $\bar{f}:A_1 \to A_2$ algebraic, the functoriality in the abelian part gives us an extension 
    \[
       \bar{f}^*G_2:=\operatorname{Ext}_{\mathrm{alg}}( \cdot , T_2)(\bar{f})(G_2) \cong \operatorname{Ext}_{\an}( \cdot , T_2)(\bar{f})(G_2),
    \]
    which is a pullback in both the algebraic and the analytic categories, and comes naturally with an algebraic map $\beta: \bar{f}^*G_2 \to G_2$ that projects onto $\bar{f}$.
    Similarly, given $f_T:T_1 \to T_2$ algebraic, the functoriality in the toric part gives us an extension
    \[
        (f_T)_*G_1:= \operatorname{Ext}_{\mathrm{alg}}( A_1 , \cdot)( f_T)(G_1) \cong \operatorname{Ext}_{\an}( A_1 , \cdot)(f_T)(G_1),
    \]
    which is a pushout in both the the analytic and algeraic categories, and comes with an algebraic map $\alpha:G_1 \to (f_T)_*G_1$ restricting to $f_T$ on the toric part.

    We summarize the construction up to now with a diagram, where the vertical arrows form exact sequences and all the squares commute.
 
\[\begin{tikzcd}
	{T_1} & {T_2} & {T_2} & {T_2} \\
	{G_1} & {(f_T)_*G_1} & {\bar{f}^*G_2} & {G_2} \\
	{A_1} & {A_1} & {A_1} & {A_2}
	\arrow["{f_T}", from=1-1, to=1-2]
	\arrow["{\iota_1}"', hook, from=1-1, to=2-1]
	\arrow["\id", from=1-2, to=1-3]
	\arrow["{(f_T)_*\iota_1}", hook, from=1-2, to=2-2]
	\arrow["\id", from=1-3, to=1-4]
	\arrow["{\bar{f}^*\iota_2}", hook, from=1-3, to=2-3]
	\arrow["{\iota_2}", hook, from=1-4, to=2-4]
	\arrow["\alpha", from=2-1, to=2-2]
	\arrow["{\pi_1}"', two heads, from=2-1, to=3-1]
	\arrow["\lrcorner"{anchor=center, pos=0.125, rotate=180}, draw=none, from=2-2, to=1-1]
	\arrow["{(f_T)_*\pi_1}", two heads, from=2-2, to=3-2]
	\arrow["\beta", from=2-3, to=2-4]
	\arrow["{\bar{f}^*\pi_2}", two heads, from=2-3, to=3-3]
	\arrow["\lrcorner"{anchor=center, pos=0.125}, draw=none, from=2-3, to=3-4]
	\arrow["{\pi_2}", two heads, from=2-4, to=3-4]
	\arrow["\id", from=3-1, to=3-2]
	\arrow["\id", from=3-2, to=3-3]
	\arrow["{\bar{f}}", from=3-3, to=3-4]
\end{tikzcd}\]
We want now to construct an analytic group homomorphism $\theta: (f_T)_*G_1 \to \bar{f}^*G_2$ making the diagram above commute and such that $\beta \circ \theta \circ \alpha = f$.
By \cite[Lemma 10.1.3.3]{DeligneHodgeIII}, the map $\theta$ must then be algebraic, and so must $f$.

Such a map is uniquely determined by the pullback and pushout universal properties in the analytic categories applied to the maps $f:G_1 \to G_2$, the projection $G_1 \to A_1$, the inclusion $T_2 \to G_2$ and the trivial map $T_2 \to A_1$.
\end{proof}

\section{Different notions of optimality}

Let $G$ be a semiabelian variety over $K$ and suppose that we are given a subset $\Sigma$ of the set of translates of semiabelian subvarieties of $G$. 
Suppose moreover that $\Sigma$ contains the set $\Sigma_0$ of all translates of semiabelian subvarieties of $G$ by torsion points and that $\Sigma$ is stable under taking irreducible components of intersections.

We define the $\Sigma$-closure $\langle V \rangle_\Sigma$ of $V \subseteq G$ as the subvariety in $\Sigma$ that contains $V$ and is minimal with this property with respect to inclusion. We define the $\Sigma$-defect $\delta_\Sigma(V)$ of $V$ as $\dim \langle V \rangle_\Sigma - \dim V$. 
Moreover, if $W \subseteq V$ are subvarieties of $G$, we say that $W$ is $\Sigma$-optimal for $V$ in $G$ if $\delta_\Sigma(U) > \delta_\Sigma(W)$ for every subvariety $W \subsetneq U \subseteq V$. 
We write $\delta$ for the usual defect, i.e. for $\delta_{\Sigma_0}$.

\begin{prop}
\label{prop:sigma_defect_condition}
For all subvarieties $W \subseteq V \subseteq G$, we have that
\[ \delta(V) - \delta_\Sigma(V) \leq \delta(W) - \delta_\Sigma(W).\]
Consequently, if $W$ is optimal for $V$ in $G$, then $W$ is $\Sigma$-optimal for $V$ in $G$.
\end{prop}

\begin{proof}
The proofs of \cite[Propositions 4.3 (ii) and 4.5]{HabeggerPila16} go through also in this setting.
\end{proof}

\begin{example}\label{example:sigma-optimality}
For us, the following choices of $\Sigma$ will be important:
\begin{enumerate}
\item[(i)] For $q' \in G(K)$, we let $\Sigma(q')$ be the set of subvarieties $S \subseteq G$ such that $S \times \{q'\}$ is an irreducible component of the intersection of a special subvariety of $G \times G$ with $G \times \{q'\}$. In the language of \cite{BarroeroDillCategories2}, these are the $\Sigma(q')$-special subvarieties, cf. \cite[Lemma 5.4]{BarroeroDillCategories2}. It follows from \cite[Proposition 5.11]{BarroeroDillCategories2} that irreducible components of intersections of elements of $\Sigma(q')$ are again in $\Sigma(q')$ (the intersection of $S_1$ and $S_2$ is equal to the preimage of $S_1 \times S_2$ by the diagonal map). We call these subvarieties \emph{$q'$-special} and will also speak of \emph{$q'$-defect} and of \emph{$q'$-optimality} instead of $\Sigma(q')$-defect and $\Sigma(q')$-optimality respectively.
\item[(ii)] If $G$ is a geometric fiber of $\mathcal{P}^\times_{g,t} \to (\mathcal{A}_g^\dual)^{[t]}$ over a (not necessarily closed) point, we let $\Sigma_{\mathrm{Rib}}$ denote the set of irreducible components of intersections of special subvarieties of $\mathcal{P}^\times_{g,t}$ with $G$.
By \cite[Theorem 1.4]{GuHuang24}, this is equivalent to intersecting $G$ with the subvarieties of Ribet type.
It was proven ibidem (Theorem 4.9) that all irreducible components of such intersections are translates of a semiabelian subvariety of $G$.

Moreover, as a consequence of \cite[Proposition 4.7]{GuHuang24}, all semiabelian subschemes, and hence torsion translates of them, of fibers of $\mathcal{P}^\times_{g,t} \to (\mathcal{A}_g^\dual)^{[t]}$ are of Ribet type.
Finally, since the set of special subvarieties of $\mathcal{P}^\times_{g,t}$ is closed under taking irreducible components of intersections, the same must be true after intersecting with $G$.

Throughout this paper, whenever a fiber of $\mathcal{P}^\times_{g,t}$ is fixed, we will refer to the \emph{Ribet defect} $\delta_{\mathrm{Rib}}$ and \emph{Ribet optimal} subvarieties to mean defect and optimality with respect to $\Sigma_{\mathrm{Rib}}$.
\end{enumerate}
\end{example}

\begin{lemma}\label{lem:ribet-defect}
Suppose that $\mathcal{W}$ is a subvariety of $\mathcal{P}^\times_{g,t}$ that project to a subvariety $S$ of $(\mathcal{A}^\vee_g)^{[t]}$. Let $W$ denote the geometric generic fiber $W \to S$. Then $\delta(\mathcal{W}) = \delta_{\mathrm{Rib}}(W) + \delta(S)$.
\end{lemma}

\begin{proof}
This follows immediately from the fact that a special subvariety of $\mathcal{P}^\times_{g,t}$ contains $\mathcal{W}$ if and only if it projects to a special subvariety of $(\mathcal{A}^\vee_g)^{[t]}$ that contains $S$ and its geometric fiber over the generic point of $S$ contains $W$.
\end{proof}

\section{Field shrinking}\label{sec:field-shrinking}

For the proof of Theorem \ref{thm:mainthm}, we induct on $\dim G + m$, the case $\dim G + m \leq 1$ being trivial.

So let $G$ be a semiabelian variety over $K$ and suppose that the implication in Theorem \ref{thm:mainthm} holds for all subvarieties of semiabelian varieties such that the dimensions sum up to less than $\dim G + m$. Suppose moreover that the hypothesis of Theorem \ref{thm:mainthm} holds for $G$. We want to show that the conclusion of Theorem \ref{thm:mainthm} also holds for $G$.

We apply Theorem \ref{thm:universal-family} to $G$ to find $S$ and a semiabelian variety $G_0$ over $\overline{\Qbar(S)} \hookrightarrow K$ such that $G$ is isogenous to $(G_0)_K$. By \cite[Lemma 10.6]{BarroeroDillCategories}, $\ZP(G,m)$ is equivalent to $\ZP((G_0)_K,m)$. By the same lemma, the hypothesis of Theorem \ref{thm:mainthm} for $G$ implies the same hypothesis for $(G_0)_K$ (or equivalently: for $G_0$).

We want to further reduce the proof of Theorem \ref{thm:mainthm} to the case where $K = \overline{\Qbar(S)}$ and $G = G_0$. To this end, we want to apply \cite[Theorem 10.7]{BarroeroDillCategories} with $\mathcal{S}$ equal to the class of all semiabelian varieties $H/H'$, where $H' \subseteq H$ are semiabelian subvarieties of $G_0$. We obtain that, if $\ZP(H/H',m)$ holds for all such $H' \subseteq H$, then $\ZP((G_0)_K,m)$ and therefore $\ZP(G,m)$ holds.

But if $\dim(H/H') < \dim G_0$, then $\ZP(H/H',m)$ holds by induction since any quotient of two nested semiabelian subvarieties of $H/H'$ is isomorphic to a quotient of two nested semiabelian subvarieties of $G_0$. On the other hand, if $\dim(H/H') = \dim G_0$, then $H = G_0$ and $H' = \{0\}$. We conclude that it is enough to prove Theorem \ref{thm:mainthm} in the case where $G = G_0$ and $K = \overline{\Qbar(S)}$.

\section{A proposition about special and weakly special subvarieties}
In this section and the next one we will be working in the language of connected mixed Shimura varieties.
We recall in particular the definition of special and weakly special subvarieties.
For a more in-depth treatment, see \cite{PinkPhd} or \cite{Gao17}.
\begin{defn}
    Let $(P, X^+)$ be a connected mixed Shimura datum.
    A \emph{special subset} of $X^+$ is a set $Y^+ \subseteq X^+$ such that there exists an algebraic subgroup $Q$ of $P$
    with $(Q, Y^+)$ a Shimura subdatum of $(P, X^+)$.
    A \emph{weakly special subset} of $X^+$ is a set of the form $N(\R)^+U_N(\CC)\tilde y\subseteq X^+$ for $(Q, Y^+)$ a Shimura subdatum of $(P, X^+)$, $N$ a normal subgroup of $Q$, and $\tilde y \in Y^+$, where $U_N = U \cap N$ and $U \subseteq P$ is the normal algebraic subgroup corresponding to the weight $(-1,-1)$ part of the adjoint representation.

    For a connected mixed Shimura variety with connected mixed Shimura datum $(P, X^+)$, a special (resp. weakly special) subvariety is the image via the uniformization map of a special (resp. weakly special) subset of $X^+$.
\end{defn}
These notions allow us to talk, in this more general setting, of defect, as the difference in dimension between
a variety and the smallest special subvariety containing it, and optimality.
Similarly, we can also talk about weak defect and weak optimality, by working with weakly special subvarieties instead of the special ones.

\medskip

Let $(\GSp_{2g} \ltimes W_{2g, t},X^+_{2g,t})$ be the Shimura datum associated to $\mathcal{P}^\times_{g,t}$.
Recall (see, for example, \cite[Section 5]{GuHuang24}) that the variety underlying $W_{2g, t}$ (or $P^u$ as it is called in \cite{GuHuang24}) is equal to a product $\mathbb{G}_{a,\Q}^{2g \times t} \times \mathbb{G}_{a,\Q}^{2g} \times \mathbb{G}_{a,\Q}^{t}$. Moreover, the group law on $W_{2g, t}$ is given by \[(\vect{x}, y, \vect{z}) \cdot (\vect{x}', y', \vect{z}') = (\vect{x} + \vect{x}', y+y', \vect{z}+ \vect{z}' + \vect{x}y'),\]
where $\mathbb{G}_{a,\Q}^{2g \times t}$ is identified with $\Mat_{t \times 2g}$.
By \cite[Lemma 5.4]{GuHuang24} (see also \cite[Proposition 4.5]{BertrandEdixhoven}), we can identify $X_{2g,t}^+ = \H_g \times \Mat_{1, g}(\CC)^t \times \Mat_{g, 1}(\CC) \times \CC^t$ as a complex variety.
The corresponding action by $\GSp_{2g} \ltimes W_{2g, t}$ is also explicitly computed in \cite{BertrandEdixhoven}.

As a Shimura datum, $(\GSp_{2g} \ltimes W_{2g, t},X^+_{2g,t})$ comes with the information of a specified normal subgroup $U_{2g, t} \lhd \GSp_{2g} \ltimes W_{2g, t}$, the so-called ``weight $-2$ part''.
In particular, we have $U_{2g, t} \leq W_{2g, t}$, and, under the factorization defined above, it is exactly $\{0\} \times \{0\} \times \mathbb{G}_{a,\Q}^{t}$.
We will write $V_{2g, t}$ for the quotient $W_{2g, t}/U_{2g, t}$, so that we can identify $(\GSp_{2g} \ltimes W_{2g, t})/U_{2g, t}$ with $\GSp_{2g} \ltimes V_{2g, t}$ and $V_{2g, t}$ with $\mathbb{G}_{a,\Q}^{2g \times t} \times \mathbb{G}_{a,\Q}^{2g}$.
This factorization is compatible with the $\GSp_{2g}$-action.

The $\GSp_{2g}$-compatible factorization of $V_{2g, t}$ induces projection maps on each of the factors.
In particular, we will consider the map
\[\pi_{\sab}: \GSp_{2g} \ltimes W_{2g, t} \to \GSp_{2g} \ltimes \Ga^{2g \times t}\]
obtained by composing the quotient by $U_{2g, t}$ and the appropriate projection map.
$\pi_\sab$ is in itself a quotient by a subgroup $\ker(\pi_\sab)$ of $W_{2g, t}$ that coincides with $\{0\} \times \mathbb{G}_{a,\Q}^{2g} \times \mathbb{G}_{a,\Q}^{t}$ under the above identification. As such, $\pi_\sab$ extends to a morphism of Shimura data 
\[
\pi_\sab:(\GSp_{2g} \ltimes W_{2g, t},X^+_{2g,t}) \to ( \GSp_{2g} \ltimes \Ga^{2g \times t}, X^+_{\sab}),
\]
corresponding to the Shimura morphism $\mathcal{P}^\times_{g,t,\CC} \to (\mathcal{A}_{g,\CC}^\dual)^{[t]}$.
In particular, $X^+_{\sab}$ is isomorphic to $\H_g \times \Mat_{1, g}(\CC)^t$ as a complex variety, $\pi_\sab^{\#}:X^+_{2g, t} \to X^+_\sab$ is the natural projection, and for every $x \in X^+_{2g, t}$ with $\pi_{\sab}(x) = y \in X^+_\sab$, the fiber $\pi_\sab^{-1}(y)$ is isomorphic to $\Mat_{g, 1}(\CC) \times \CC^t$ as a complex variety and in bijection with $\Ga^{2g}(\R) \times \Ga^t(\CC)$, with the correspondence given by left action of elements of this last one on $x$ (see \cite[2.18]{PinkPhd}).

Furthermore, suppose that
\[ x= (\tau_{x}, \vect{u}_x, v_x, \vect{w}_x) \in \H_g \times \Mat_{1, g}(\CC)^t \times \Mat_{g, 1}(\CC) \times \CC^t\]
and set $x_0 = (\tau_{x}, \vect{u}_x, 0, 0)$.
It is easy to check, using the explicit computations for the group action done after \cite[Proposition 4.5]{BertrandEdixhoven}, that the morphism of real analytic manifolds
\[ \Ga^{2g}(\R) \times \Ga^t(\CC) \mapsto \{\tau_x\} \times \{\vect{u}_x\} \times \Mat_{g, 1}(\CC) \times \CC^t \simeq \Mat_{g, 1}(\CC) \times \CC^t\]
given by the action on $x_0$ is actually a group homomorphism.
Observe that this group law on the fibers of $\pi_\sab^{\#}$ is the one that induces, after uniformization, the partial group law on $\mathcal{P}^\times_{g,t,\CC}$ making it a semiabelian scheme over $(\mathcal{A}_{g,\CC}^\dual)^{[t]}$.
Furthermore, the action of $\Ga^{2g}(\R) \times \Ga^t(\CC)$ on each fiber of $\pi_\sab^\#$ coincides with left translation with respect to the partial group law.
More specifically, for $\xi = (y_1, y_2, z) \in \Ga^{2g}(\R) \times \Ga^t(\CC)$, $x=(\tau_{x}, \vect{u}_x, v_x, \vect{w}_x) \in X_{2g, t}^+$, and $x_0$ as above, we have
\[
\xi \cdot x = x + \xi \cdot x_0.
\]

Recall that the uniformization map of $\mcal{P}^\times_{g, t}$ is actually given as the quotient by a congruence subgroup $\Gamma$ of $(\GSp_{2g} \ltimes W_{2g, t})(\Q)$
with $\Gamma = \Gamma_g (\ell) \ltimes W_{2g, t}(\Z)$, where $\Gamma_g (\ell)$ is the principal congruence subgroup of level $\ell$ in $\Sp_{2g}(\Z)$ and $W_{2g,t}(\Z)$ is equal to $\Z^{2g \times t} \times \Z^{2g} \times \Z^t$ (see \cite[Proposition 4.6]{BertrandEdixhoven} and \cite[Proposition 5.8]{GuHuang24}).
Similarly, the uniformization map of $ (\mathcal{A}_g^{\dual})^{[t]}$ is given as the quotient by $\Gamma_g (\ell) \ltimes \Z^{2g \times t}$.
In particular, we have that $\pi_{g,t}$ and $\pi^{\#}_{\sab}$ form a commutative diagram with the uniformization maps.

Before stating the main proposition of this section, we start by stating and proving some preliminary technical lemmas.

\begin{lemma}\label{lemma:commutator_fiber}
Let $\psi, \xi \in \GSp_{2g}\ltimes W_{2g, t}$.
If $\xi \in \ker(\pi_\sab)$ then $[\psi, \xi]$ only depends on $\xi$ and $\pi_\sab(\psi)$.
\end{lemma}
\begin{proof}
    This follows from an explicit computation of the commutator.
    Let $\psi = (g, \vect x, y, \vect z)$ and $\xi= (\id, \vect 0, b, \vect c)$.
    Then $\xi^{-1} =(\id, \vect 0 , -b, - \vect c)$, while 
    \[
        \psi^{-1} = \left(g^{-1}, - \mu(g)^{-1} \vect x g^{-1}, - g^{-1} y, - \mu(g)^{-1} [z - x g^{-1}y] \right).
    \]
    So we can compute
    \begin{align*}
        \psi \xi \psi^{-1} &= (g, \vect x, g b +y, \vect z + \mu (g) \vect c + \vect x  b) \psi^{-1} \\
        &= (\id, \vect 0, g (- g^{-1}y) + gb + y, \vect z + \mu(g) \vect c + \vect x b - z + \vect x g^{-1} y + \vect x (- g^{-1}y) )\\
        &= (\id, \vect 0, gb, \mu(g) \vect c - \vect x b).
    \end{align*}
    Hence $\psi \xi \psi^{-1} \xi^{-1}= (\id, \vect 0, gb -b, \mu(g) \vect c - \vect c + \vect x b)$ and is independent of $y$ and $\vect z$, so depends only on $\xi$ and $\pi_\sab(\psi)$, as desired.
\end{proof}

\begin{lemma}
\label{lemma:squared_off_shimura}
Let $g \in \N$ and $t \in \Z_{\geq 0}$ and let $(Q,Y^+)$ be a Shimura subdatum of $(\GSp_{2g} \ltimes W_{2g, t},X^+_{2g,t})$.
Consider the subgroup $\pi_\sab(Q) \times \{0\} \times \{0\}$ of $\GSp_{2g} \ltimes W_{2g, t}$, and
\[
    Q_1 := \langle \pi_\sab(Q) \times \{0\} \times \{0\}, Q_\fib \rangle.
\]
Let $y=( \tau, \vect u, v, \vect w) \in Y^+$ and $y_0 =(\tau, \vect u, 0, \vect 0)$.
Then, $Q_1 \cap \ker(\pi_\sab) = Q_\fib$ and $(Q_1, Q_1(\R)^+U(\CC) \cdot y_0)$ is a Shimura subdatum of $(\GSp_{2g} \ltimes W_{2g, t}, X^+_{2g, t})$.
\end{lemma}
\begin{proof}
For the first part, notice that $\pi_\sab(Q_1) = \pi_\sab(Q)$, so by Lemma \ref{lemma:commutator_fiber} $Q_\fib$ is a normal subgroup of $Q_1$.
So, every element of $Q_1$ can be written as a product of an element in $Q_\fib$ and an element in $\pi_\sab(Q) \times \{0\} \times \{0\}$.
It easily follows that $Q_1 \cap \ker(\pi_\sab) = Q_\fib$, and $Q_1 \cap U_{2g, t} = U$.
Let also $W_1 = Q_1 \cap W_{2g, t}$ and $G_1=Q_1/W_1$.
It is easy to check that $W_1$ is the unipotent radical of $Q_1$, and that $G_1 = Q / W_Q$.
For the second part, we check from \cite[Definition 3.1]{BarroeroDillCategories} that $(Q_1, Q_1(\R)^+U(\CC) \cdot y_0)$ is a Shimura datum, as it trivially comes with an inclusion into $(\GSp_{2g} \ltimes W_{2g, t}, X^+_{2g, t})$.
Using the nomenclature there, the property (MSD.a) follows from the corresponding property for $(\GSp_{2g} \ltimes W_{2g, t}, X^+_{2g, t})$, since the maps of interest are obtained by restriction. 
For (MSD.b) and (MSD.c), it is enough to show that $Q_1$ is compatible with the Hodge structure of $(\GSp_{2g} \ltimes W_{2g, t}, X^+_{2g, t})$, since clearly the unipotent radical of $Q_1$ is $Q_1 \cap W_{2g, t}$.
This easily follows from the fact that both $\pi_{\sab}(Q)$ and $Q_{\fib}$ are compatible with the Hodge filtration.
(MSD.d) follows from the fact that $(Q, Y^+)$ is a Shimura datum (as $Q/W_Q$ and $Q_1/W_{Q_1}$ are the same group).
The same is the case for (MSD.e), as the only place where components that are not $\Q$-split tori can arise is in $G / G^{\operatorname{der}}$.
But since $Q$ is part of a Shimura subdatum, $G / G^{\operatorname{der}}$ is an almost-direct product of a $\Q$-split torus with a torus of compact type defined over $\Q$.
\end{proof}

\begin{prop}\label{prop:weakly-special-dichotomy}
Let $g \in \N$ and $t \in \Z_{\geq 0}$. 
Suppose that $(Q,Y^+)$ is a Shimura subdatum of $(\GSp_{2g} \ltimes W_{2g, t},X^+_{2g,t})$ and that $N$ is a connected normal algebraic subgroup of $Q$ with semisimple reductive part, and fix $y \in Y^+$.
Set $U_N =N \cap U_{2g, t}$, $S = \unif(Y^+)$, and $T = \unif(N(\R)^+U_N(\CC)y)$ and write $\pi: \mathcal{P}^\times_{g,t,\CC} \to (\mathcal{A}_{g,\CC}^\dual)^{[t]}$ for the natural projection.
Set $N_{\fib} = N \cap \ker(\pi_{\sab})$.
    \begin{enumerate}
    \item[(i)] If $\dim N_{\fib} > 0$, then every geometric fiber of $\pi|_T: T \to \pi(T)$ is a union of translates of a positive-dimensional semiabelian subvariety of the corresponding fiber of $(\mathcal{P}^\times_{g,t,\CC})|_{\pi(T)}$.
    \item[(ii)] If $\dim N_{\fib} = 0$, then every geometric fiber of 
    \[\pi|_{S \cap \pi^{-1}(\pi(T))}: S|_{\pi(T)} \to \pi(T)\]
    is a union of translates of a semiabelian subvariety of the corresponding fiber of $(\mathcal{P}^\times_{g,t,\CC})|_{\pi(T)}$ and this semiabelian subvariety is isomorphic to the base change of a semiabelian variety defined over $\CC$.
    \end{enumerate}
\end{prop}
\begin{proof}

Let $\eta: \Spec L \to \pi(T)$ be an arbitrary geometric point with $L$ an algebraically closed field that contains $\CC$. We claim that it suffices to prove (i) if $L = \CC$ and that for (ii), it suffices to prove that each fiber of $S|_{\pi(T)}$ over a $\CC$-point of $\pi(T)$ is a translate of a semiabelian subvariety and that the semiabelian subvarieties one obtains in this way by varying the $\CC$-point are all isomorphic to each other.

We start by proving this claim. Let $Z$ denote the Zariski closure of $\eta(\Spec L)$. There exists some subfield $F \subseteq \CC$ such that $S$, $T$, and $Z$ are all base changes of subvarieties defined over $F$ and such that $F$ has finite transcendence degree over $\Qbar$. It follows that $\eta$ factors through a morphism $\Spec \overline{F(Z)} \to (\mathcal{A}^\dual_{g,F})^{[t]}$. For (i), we can now choose any $F$-homomorphism $\overline{F(Z)} \hookrightarrow \CC$ and apply (i) for the fiber over the corresponding $\CC$-point $\eta_\CC$ of $\pi(T)$. We can then use that every semiabelian subvariety of the fiber over that $\CC$-point is already defined over $\overline{F(Z)}$. For (ii), we choose an $F$-point $z \in Z(F)$, which yields a $\CC$-point of $Z$ in a natural way. Since, by hypothesis, the semiabelian subvariety that (ii) produces for this fiber is isomorphic to the semiabelian subvariety that (ii) produces for the fiber of $\eta_\CC$, we conclude that the latter one is isomorphic to a semiabelian subvariety defined over $F$. But this implies that also the corresponding semiabelian subvariety of the fiber over $\eta$ must be isomorphic to a semiabelian subvariety defined over $F \subseteq \CC \subseteq L$.

Let $W=Q \cap W_{2g, t}$ denote the unipotent radical of $Q$, let $U = W \cap U_{2g, t} \subseteq W$ denote the weight $-2$ part of $Q$, and set $G = Q/W \subseteq \GSp_{2g}$.
Let also $Q_\fib$ denote the intersection $Q \cap \ker(\pi_\sab)$.
Since $\ker(\pi_\sab)$ is a normal subgroup of $\GSp_{2g} \ltimes W_{2g, t}$, we also have that $Q_\fib$ is normal in $Q$. Let $Q_1$ be as in Lemma \ref{lemma:squared_off_shimura}.

We write $W_N = N \cap W_{2g, t}$ for the unipotent radical of $N$ and $U_N$ for $N \cap U$.

We first prove (i). Fix $b \in \pi(T)$ and recall that $\pi$ is the Shimura morphism corresponding to $\pi_\sab$ defined above.
In particular, we have that
\[\pi^{-1}(b) = \unif((\pi_\sab^\#)^{-1}(\unif^{-1}(b))).\]
Let $(\tau, \vect u) \in \H_g \times \Mat_{1, g}(\CC)^t $ be such that $\unif(\tau, \vect u) = b$ and let $\tilde y \in N(\R)^+U_N(\CC)y$ be such that $\pi_\sab^\#(\tilde y) = (\tau, \vect u)$.
Note that up to maybe changing the choice of $(\tau, \vect u)$, one such $\tilde y$ must exist, as $b \in \pi(T)$ by assumption.
Without loss of generality, we may (and will) also assume $\tilde y = y$.

Let now $\xi \in \ker(\pi_\sab)(\R)U_{2g, t}(\CC) \leq (\GSp_{2g} \ltimes W_{2g, t})(\R)^+ U_{2g, t}(\CC)$ be such that $y = \xi \cdot y_0$, where $y_0 = ( \tau, \vect u, 0, 0)$. Note that since $U_{2g, t} \leq \ker(\pi_\sab)$, we have $\xi \in \ker(\pi_\sab)(\CC)$,
and $y_0 =( \tau, \vect u, 0, 0)$ is uniquely determined by $(\tau, \vect u)$.
We then have
\begin{align*}
\left(N(\R)^+U_N(\CC)y \right)\cap (\pi_\sab^\#)^{-1}(\tau, \vect u) 
&= \left[N(\R)^+U_N(\CC) \cap  \left(\Ga^{2g}(\R) \times \Ga^t(\CC) \right)\right]y \\
&= \left[N_\fib(\R)U_{N}(\CC)\right]\xi y_0 \\
&= \xi \left[N_\fib(\R)U_{N}(\CC)\right] y_0 \\
&= N_\fib(\R)U_{N}(\CC)y_0 + \xi \cdot y_0,
\end{align*}
where the third ``$=$'' follows from the fact that $\ker(\pi_\sab)$ is abelian.
In particular, we have that $N(\R)^+U_N(\CC)y$ intersected with the fiber of $\pi_\sab^\#$ above $(\tau, \vect u)$ is a translate of the analytic subgroup $N_\fib(\R)U_{N}(\CC) y_0$ of the fiber of $\pi_\sab^\#$.
Since the uniformization preserves the partial group law, it follows that
\[\unif(\left(N(\R)^+U_N(\CC)y \right)\cap (\pi_\sab^\#)^{-1}(\tau, \vect u))\]
is a translate of
\[\unif(N_\fib(\R)U_{N}(\CC) y_0),\]
which is a weakly special subvariety since $N_\fib$ is a normal subgroup of $Q_1$, and therefore a group subvariety of $\pi^{-1}(b)$.
This group subvariety is positive-dimensional if and only if $N_\fib$ is.
Moreover, $\pi^{-1}(b)$ is equal to a countable union of such translates of group subvarieties, indexed by the $(\tau', \vect u')$ such that $\unif(\tau', \vect u') = b$.
As $\pi^{-1}(b)$ is itself a variety, it follows that this countable union is in fact a finite union.

We are only left with showing that all these translates of group subvarieties are actually all translates of the same subvariety.
Let $(\tau, \vect u)$ and $(\tau', \vect u')$ be two elements of $\H_g \times \Mat_{1, g}(\CC)^t$ such that $\unif(\tau, \vect u) =\unif(\tau', \vect u')= b$, and such that there exist $\tilde y, y' \in N(\R)^+U_N(\CC)y $ with $\pi^{\#}_{\sab}(\tilde y) = (\tau, \vect u)$ and $\pi^{\#}_{\sab}(y') = (\tau', \vect u')$.
Again without loss of generality we may assume that $\tilde y = y$.
In particular, there exists $\gamma \in \Gamma \cap Q$ such that $\pi_\sab^\#(\gamma \cdot y') =\pi_\sab^\#(y)$,
so $\pi_\sab(\gamma) \cdot  (\tau', \vect u') = (\tau, \vect u)$. Recall that we defined above $y_0 = (\tau, \vect u, 0, 0) \in X^+_{2g, t}$. Since $\pi_\sab^\#(\gamma \cdot y') =\pi_\sab^\#(y) = \pi_\sab^\#(y_0)$, there exists $\xi \in \ker(\pi_\sab)(\R)U_{2g, t}(\CC)$ such that $\xi \cdot y_0 = \gamma \cdot y'$. Therefore, we have
\begin{align*}
    \gamma \left(N_\fib(\R)U_{N}(\CC)\right) \cdot y' 
    &= \left(N_\fib(\R)U_{N}(\CC)\right) \gamma \cdot y' \\
    &= \left(N_\fib(\R)U_{N}(\CC)\right) \xi \cdot y_0 \\
    &= \left(N_\fib(\R)U_{N}(\CC) \cdot y_0 \right) + \xi \cdot y_0,
\end{align*}
where we used that $\ker(\pi_\sab)$ is abelian and normal in $\GSp_{2g} \ltimes W_{2g, t}$, and that $N_\fib$ and $U_N$ are normal in $Q$.
Passing to uniformizations, we get exactly that 
\[\unif(\left(N_\fib(\R)U_{N}(\CC)\right) y')\]
is a translate of
\[\unif(\left(N_\fib(\R)U_{N}(\CC)\right) y_0),\]
as desired.

We next show (ii). We start by observing that, since $N_\fib$ is a subgroup variety of $\Ga^{2g + t}$, it must be connected.
In particular, it is zero-dimensional if and only if it is trivial, and we will assume from now on that this is the case.
So, we have that $U_N = \{0\}$.

Recall that $V_{2g, t} = W_{2g, t}/U_{2g, t}$ can be written as a product $\mathbb{G}_{a,\Q}^{2g \times t} \times \mathbb{G}_{a,\Q}^{2g}$ compatibly with the $\GSp_{2g}$ action. Let $G_N = N/W_N \leq G$ and let 
\[N' := \pi_\sab(N) \times \{0\} \times \{0\} \leq \GSp_{2g} \ltimes W_{2g, t}.\]
It is easy to check that $N'$ is a subgroup.

Recall that we defined $Q_\fib=Q \cap \ker(\pi_\sab) = W \cap \ker(\pi_\sab)$, and notice that $U \leq Q_\fib$.
We will denote by $V_\fib$ the quotient $Q_\fib /U$.

Since $N \leq Q$, both $Q_\fib$ and $V_\fib$ are stable under the action of $G_N$.
So the algebraic subgroup
\[
Q_2 := \langle N', Q_\fib \rangle
\]
is contained in $Q_1$ and $G_N \ltimes W_{2g,t}$.
It is also easy to see that $Q_2$ is a normal subgroup of $Q_1$.
Recall from part (i) that we defined $y_0$ as  $(\tau, \vect u, 0, 0)$. 
Since by Lemma \ref{lemma:squared_off_shimura} $(Q_1, Q_1(\R)^+U(\CC) \cdot y_0)$ is a Shimura subdatm and $Q_2 \triangleleft Q_1$, we have that $\unif(Q_2 \cdot y_0)$ is a well defined algebraic variety.
We claim that every fiber of $\unif(Q_2 \cdot y_0)$ over a $\CC$-point of $\pi(T)$ is a semiabelian variety, of which the corresponding fiber of $S|_{\pi(T)} \to \pi(T)$ 
is a union of translates, and that all semiabelian varieties obtained in this way are isomorphic to each other, 

We start by showing that $Q_2$ is actually isomorphic to the direct product of $N'$ and $Q_\fib$ (via the multiplication map), i.e. that $N' \cap Q_\fib = \{0\}$ and that every element of $N'$ commutes with every element of $Q_\fib$.
The first easily follows from the fact that $N' \cap \ker(\pi_\sab) = \{0\}$ by construction.

For the second, it follows from Lemma \ref{lemma:commutator_fiber} that
\[
[N', Q_\fib] = [N, Q_\fib] \subseteq N \cap \ker(\pi_\sab) = \{0\},
\]
where the containment is due to the normality of $N$ and $\ker(\pi_\sab)$.
In particular we have that $Q_2 =\langle N', Q_\fib \rangle \cong N' \times Q_\fib$. 

Clearly, by construction, $\pi_\sab(Q_2) = \pi_\sab(N)$, so $\pi (\unif (Q_2 \cdot y_0)) = \pi(T)$, and $Q_2 \cap \ker(\pi_\sab) = Q_\fib$.
We claim now that all the fibers of $\unif (Q_2 \cdot y_0)$ are (possibly non connected) algebraic subgroups of the corresponding fiber of $\mcal{P}^\times_{2g, t}$.
It follows by the argument in part (i) taking $N=Q$ that the fibers of $S$ are union of translates of it. Since $\unif$ preserves the group structure, it is enough to show that for every $(\tau', \vect u') \in \pi_\sab^\#(Q_2 \cdot y_0)$, then actually $(\tau', \vect u', 0, 0) \in Q_2 \cdot y_0$.
Let $\psi \in Q_2$ such that $\pi_\sab^\#(\psi \cdot y_0) = (\tau'\vect u')$, and write $\psi = \psi_0 \xi$, with $\psi_0 \in N'$ and $\xi \in Q_\fib$.
Then it is easy to check with the explicit formula of the action given in \cite{BertrandEdixhoven} that $\psi_0 \cdot y_0 = (\tau', \vect u', 0, 0)$.
Notice that since $\unif$ is a continuous map, actually all the fibers of $\pi$ must be connected, and a posteriori we deduce that the fibers of $\unif (Q_2 \cdot y_0)$ are actually semiabelian subvarieties, and the ones over $\CC$-points of the base can all be written as $\unif(Q_\fib(\R)U(\CC) \cdot y'_0)$ for a certain $y'_0=(\tau', \vect u', 0, \vect 0)$.

It is only left to prove that the fibers of $\unif(Q_2 \cdot y_0)$ over $\CC$-points of $\pi(T)$ are all isomorphic to each other. In other words, we want to say that given $y'_0 = (\tau', \vect u', 0, \vect 0)$, there exists an algebraic isomorphism $\unif(Q_\fib(\R)U(\CC) \cdot y_0) \cong\unif(Q_\fib(\R)U(\CC) \cdot y'_0)$.
Recall that the uniformization map $\unif$ is given analytically as the quotient map by a congruence subgroup $\Gamma = \Gamma_g(\ell) \ltimes W_{2g, t}(\Z)$.
In particular, 
\[
\unif(Q_\fib(\R)U(\CC) \cdot y_0) = \frac{Q_\fib(\R)U(\CC) \cdot y_0}{Q_\fib(\Z)},
\]
and similarly for $\unif(Q_\fib(\R)U(\CC) \cdot y'_0)$.
Let $\psi_0 \in N'(\R)^+$ be such that $y'_0 = \psi_0 \cdot y_0$, as above, and observe that $\psi_0$ commutes with all the elements of $Q_\fib$.
Acting by $\psi_0$ thus induces a map
\[
    \psi_0: Q_\fib(\R)U(\CC) \cdot y_0 \to \psi_0 Q_\fib(\R)U(\CC) \cdot y_0 =Q_\fib(\R)U(\CC) \cdot y'_0.
\]
which descends to the quotients
\[
    \psi_0: \frac{Q_\fib(\R)U(\CC) \cdot y_0}{Q_\fib(\Z)} \to \frac{Q_\fib(\R)U(\CC) \cdot y'_0}{\psi_0 Q_\fib(\Z) \psi_0^{-1}}=\frac{Q_\fib(\R)U(\CC) \cdot y'_0}{Q_\fib(\Z)},
\]
where we used that $\psi_0$ commutes with every element of $Q_\fib$.
In particular, $\psi_0$ induces a bijection from $\unif(Q_\fib(\R)U(\CC) \cdot y_0)$ to $\unif(Q_\fib(\R)U(\CC) \cdot y'_0)$.
By \cite[1.18(a)]{PinkPhd}, this bijection is an analytic isomorphism, and since it sends 0 to 0 it is also a group homomorphism.
It is only left to show that it is an algebraic map.
But this now follows from Proposition \ref{prop:analytic_vs_algebraic} and the fact that $\psi_0$ fixes $U(\CC)$.
\end{proof}

\section{A structure theorem}
Recall from the previous section that we denote by $(\GSp_{2g} \ltimes W_{2g, t},X^+_{2g,t})$ the Shimura datum associated to $\mathcal{P}^\times_{g,t}$,
coming with the uniformization map
\[ 
\unif : X^+_{2g, t} \cong \H_g \times \Mat_{1, g}(\CC)^t \times \Mat_{g, 1}(\CC) \times \CC^t \to \mathcal{P}^\times_{g,t}(\CC).
\]
Let $U_{2g, t} \trianglelefteq W_{2g, t}$ be as in the previous section, and let $V_{2g, t} = W_{2g, t} / U_{2g, t}$.
As an algebraic variety, we can write $W_{2g, t} = U_{2g, t} \times V_{2g, t}$, in such a way that the group law of $W_{2g, t}$ is given by
\[
(u, v)(u' , v') = \Big(u + u' + \frac{1}{2} [v, v'] \; , v + v'\Big),
\]
where $[\cdot, \cdot]:V_{2g, t} \times V_{2g, t} \to U_{2g, t}$ is the commutator pairing. See \cite[Section 2.2]{Gao17}.
We will use this splitting throughout this section and write $(u, v)$ to denote an element of $W_{2g, t}$.
\begin{remark}
    The factorization used in this section is not compatible with the one utilized in the previous section, however translation maps can be computed: if $\psi = (\vect{x}, y, \vect{z})$ in the notation of the previous section, in the new coordinates, we will have
    \begin{equation*}
    u_{\psi} = \vect{z} - \frac{1}{2} \vect{x} \cdot y \quad \text{and} \quad v_{\psi} = (\vect{x}, y).
    \end{equation*}
\end{remark}

As in \cite{Gao20}, call a closed complex analytic subset of $X^+$ an irreducible algebraic subset of $X^+$ if it is a complex analytic irreducible component of the intersection of $X^+$ with a Zariski closed subset of $\CC^{(g+1)(g+t)}$.
It follows from \cite[Lemmas 2.7 and 2.8 and Theorem 2.10]{Tworzewski90} that any complex analytic irreducible component of the intersection of two irreducible algebraic subsets of $X^+$ is irreducible algebraic and so we can define the Zariski closure $Z^{\Zar}$ of a closed complex analytic irreducible subset $Z$ of $X^+$ as the irreducible algebraic subset that contains it and is minimal with respect to inclusion with this property. 
This allows us to mimic the definition of optimality and define what it means for a closed complex analytic irreducible subset $Z$ to be Zariski optimal for $\unif^{-1}(\mathcal{V}) \supseteq Z$, where $\mathcal{V} \subseteq \mathcal{P}^\times_{g,t}$ is a subvariety (see \cite[Definition 8.3]{Gao20}).

\begin{thm}\label{thm:structure-theorem}
    Let $\mathcal{V} \subseteq \mathcal{P}^\times_{g,t}$ be a subvariety. There exists a finite set $\Sigma$ of  triples $(Q,Y^+,N)$ such that $(Q,Y^+)$ is a Shimura subdatum of $(\GSp_{2g} \ltimes \mathbb{G}_{a,\Q}^{2gt+2g+t},X^+)$ and $N$ is a normal subgroup of $Q$ whose reductive part is semi-simple with the following property: for every weakly optimal subvariety $\mathcal{W} \subseteq \mathcal{V}$, there exist $(Q,Y^+,N)\in \Sigma$ and $y \in Y^+$ such that
    \[ \langle \mathcal{W} \rangle_{\ws} = \unif(N(\R)^+U_N(\CC) y),\]
    where $N(\R)^+$ denotes the connected component of the identity inside of $N(\R)$.
\end{thm}

This theorem is similar to \cite[Theorem 7.1]{BaldiUrbanik} of Baldi and Urbanik, which, however, deals only with \emph{maximal} weakly atypical subvarieties.
It is possible that our statement can be deduced from their; however, we will be providing an alternative proof, following \cite[proof of Theorem 8.2]{Gao20}.

The first step is to pass from the algebraic to the complex analytic setting, by pulling back via the uniformization map.
This is done in \cite[Section 8.3]{Gao20}, and the proof goes through verbatim in the mixed Shimura setting, after replacing Theorem 8.4 with the appropriate formulation of Ax-Schanuel for mixed Shimura varieties.
Such a result has since been proven in the more general context of variations of mixed Hodge structures by Chiu \cite{Chiu} and Gao-Klingler \cite{GaoKlingler}.
We recall it here in the formulation needed as Theorem \ref{thm:ax-schanuel}.

Working in the analytic setting, it is enough to show the finiteness of the set of normal subgroups $N$ that can be completed to a triplet satisfying the conditions of Theorem \ref{thm:structure-theorem}, by \cite[Proposition 12.1]{Gao17}.
For this last finiteness, the idea is to provide a finite-to-one definable parametrization of the set of $N$'s.
Since such a set is at most countable, this immediately implies finiteness, as a set which is definable and at most countable has to be finite.
For this, it will be again crucial to have an Ax-Schanuel result. We state it in the form in which we need it and give the (well-known) deduction from the statement proved in \cite{GaoKlingler}. 

\begin{thm}[weak Ax-Schanuel for Shimura varieties]
\label{thm:ax-schanuel}
Let $\mathcal{V} \subseteq \mathcal{P}^\times_{g,t}$ be a subvariety and let $\widetilde{Z} \subseteq \unif^{-1}(\mathcal{V})$ be a closed irreducible analytic subset that is Zariski optimal for $\unif^{-1}(\mathcal{V})$. Then $\widetilde{Z}^{\Zar}$ is weakly special.
    
\end{thm}

\begin{proof}
We apply \cite[Theorem 1.1]{GaoKlingler} with $\mathcal{Z} = (\id, \unif)(\widetilde{Z})$. We find that
\begin{align*}
    \dim \widetilde{Z}^{\Zar} + \dim \unif(\widetilde{Z})^{\Zar} - \dim \widetilde{Z} &\geq \dim \mathcal{Z}^{\Zar} - \dim \mathcal{Z}\\
    &\geq \dim \langle \unif(\widetilde{Z}) \rangle_{\ws}.
\end{align*}
We choose some complex analytic irreducible component $\widetilde{Z}_1$ of $\unif^{-1}(\unif(\widetilde{Z})^{\Zar})$ that contains $\widetilde{Z}$. We have $\dim \widetilde{Z}_1 = \dim \unif(\widetilde{Z})^{\Zar}$.

The inequality above implies that
\[ \dim \widetilde{Z}^{\Zar} - \dim \widetilde{Z} \geq \dim \langle \unif(\widetilde{Z}) \rangle_{\ws} - \dim \widetilde{Z}_1.\]
Since $\dim \langle \unif(\widetilde{Z}) \rangle_{\ws} \geq \dim \widetilde{Z}_1^{\Zar}$, this contradicts the Zariski optimality of $\widetilde{Z}$ unless $\widetilde{Z}_1 = \widetilde{Z}$ and $\widetilde{Z}^{\Zar} = \widetilde{Z}_1^{\Zar}$ is weakly special.
\end{proof}

Let $\mcal{T}$ be the set of pairs $(V', G')$ consisting of a $\R$-sub-Hodge structure of $V_{2g,t,\R}$ and a connected $\R$-subgroup of $\GSp_{2g} (\R)$ that is semi-simple and has no compact factors.
Then, $\mcal{G}\coloneq \GSp_{2g} (\R) \times \GSp_{2g} (\R)$ acts on $\mcal{T}$, and the action has finitely many orbits by \cite[Proposition 12.3]{Gao17}; we fix a finite set $\Omega$ of representatives.

Let also $\Gr(U_{2g,t,\R})$ be the set of vector subspaces of $U_{2g,t,\R}$.
There exists a definable set $\Game$ parametrizing finite-to-one the elements of $\Gr(U_{2g,t,\R})$: indeed, $\Gr(U_{2g,t,\R})$ is a finite union of Grassmanians (one for every possible dimension), and each of those can be covered by finitely many affine algebraic charts; putting those together gives us $\Game$.
With a slight abuse of notation, we will identify $\Game$ with $\Gr(U_{2g,t,\R})$, and write $U' \in \Game$ to mean that $U'$ is a subspace of $U_{2g,t,\R}$.
Moreover, we extend the action of $\mathcal{G}$ on $\mathcal{T}$ to an action on $\Game \times \mathcal{T}$ by acting trivially on the $\Game$ side.

Suppose now that $U'\in \Game$ is a subgroup of $U_{2g,t,\R}$, $V'$ is a $\R$-sub-Hodge structure of $V_{2g,t,\R}$, and that the image of the commutator pairing $[V', V']$ induced by $W_{2g, t,\R}$ is contained in $U'$.
Then we can construct a subgroup $W'$ of $W_{2g, t}$ such that $W' \cap U_{2g,t,\R} = U'$ and $W'/U' =V' \subseteq V_{2g,t,\R} = W_{2g,t,\R}/U_{2g,t,\R}$, by taking $W' = \{(u, v) \st u \in U', v \in V'\}$.
If we also ask that $\Lie(W')$ is a sub-Hodge structure of $\Lie(W_{2g, t,\R})$, then such a $W'$ is also unique, and we will denote it by $U' \combine V'$.

Finally, given $(V', G') \in \mathcal{T}$, $U' \in \Game$ such that $[V', V'] \subseteq U'$, and $(\tilde{x}_W, \tilde{x}_G)\in X_{2g, t}$, we write
\[
(U', V', G')(\tilde{x}_W, \tilde{x}_G) \coloneq \{ ((U' \combine V')(\R) U'(\CC) g' \cdot \tilde{x}_W, g' \tilde{x}_G )\st g' \in G'(\R) \}.
\]

Let $\unif: X_{2g, t} \to \mcal{P}^\times_{2g, t}$ be the uniformization map, and fix $\mathfrak{F} \subseteq X_{2g, t}$ be a fundamental domain for $\unif$ such that $\unif |_\mathfrak{F}$ is definable over $\R_{\an, \exp}$.
This is possible because of \cite[Section 10.1]{Gao17}, which is based on works of \cite{PeterzilStarchenkoAV} and \cite{KlinglerUllmoYafaev}.

Consider the following definable set:
\begin{multline*}
    \Upsilon =\Big\{ \big(\tilde{y}, \vect{g}, \mathfrak{N}, w \big) \in \big(\unif^{-1}(\mcal{V}) \cap \mathfrak{F}\big) \times \mathcal{G} \times \big(\Game \times \Omega\big) \times W_{2g, t}(\R) \Big\vert
    \\ 
    \begin{aligned}
    &\mathfrak{N}=(U', V', G'), \quad [V', V'] \subseteq U', \quad
    g_2 G' g_2^{-1} \cdot g_1 V' \subseteq g_1 V' ,
       \\ 
    &\tilde{y}(\mathbb{S}) \subseteq (w, 1) \Norm\big(g_2 G' g_2^{-1} \ltimes (U' \combine g_1 V' )\big) (w^{-1}, 1)
    \Big\}
    \end{aligned}
\end{multline*}
where $\mathbb{S}$ is the Deligne torus, $\vect{g} = (g_1 , g_2)$, and $\Norm\big(g_2 G' g_2^{-1} \ltimes (U' \combine g_1 V' )\big)$ is the normalizer of $g_2 G' g_2^{-1} \ltimes (U' \combine g_1 V' )$ in $\GSp_{2g} \ltimes W_{2g, t}$.

\begin{lemma}
We have the following.
\begin{enumerate}
\item For any $\big(\tilde{y}, \vect{g}, \mathfrak{N}, w \big) \in \Upsilon$, we have that $( \vect{g} \cdot \mathfrak{N}) \tilde{y}$ is complex analytic (and hence complex algebraic since it is also semi-algebraic).
\item Any weakly special subset having non-empty intersection with $\unif^{-1} (\mathcal{V}) \cap \mathfrak{F} \neq \emptyset$ is of the form
$( \vect{g} \cdot \mathfrak{N}) \tilde{y}$ for some $\big(\tilde{y}, \vect{g}, \mathfrak{N}, w \big) \in \Upsilon$.
\end{enumerate}
\end{lemma}
\begin{proof}
    The lemma follows in the same way as in \cite[proof of Lemma 8.5]{Gao20}.
\end{proof}

Following Gao, we also define the following dimension functions, where $\dim$ always denotes the real dimensions:
\[
d\big(\tilde{y}, \vect{g}, \mathfrak{N}, w \big) = \dim_{\tilde{y}}\big( ( \vect{g} \cdot \mathfrak{N}) \tilde{y} \big)= \dim_{\tilde{y}}\big(( U', g_1V', g_2G'g_2^{-1}) \tilde{y}\big),
\]
\begin{align*}
d_{\mathcal{V}} \big(\tilde{y}, \vect{g}, \mathfrak{N}, w \big) &=\dim_{\tilde{y}} \big(\unif^{-1} (\mathcal{V}) \cap \mathfrak{F} \cap ( \vect{g} \cdot \mathfrak{N}) \tilde{y} \big) \\
&= \dim_{\tilde{y}} \Big( \unif^{-1} (\mathcal{V}) \cap \mathfrak{F} \cap ( U', g_1V', g_2G'g_2^{-1}) \tilde{y} \Big).
\end{align*}

Define
\begin{multline*}
\Xi_0 \coloneq \Big\{ \big(\tilde{y}, \vect{g}, \mathfrak{N}, w \big)\in \Upsilon \st \forall \big(\tilde{y}, \vect{g}', \mathfrak{N}', w' \big)\in \Upsilon,
( \vect{g} \cdot \mathfrak{N}) \tilde{y} \subsetneq ( \vect{g}' \cdot \mathfrak{N}') \tilde{y} \\
\Rightarrow d \big(\tilde{y}, \vect{g}, \mathfrak{N}, w \big) - d_{\mathcal{V}} \big(\tilde{y}, \vect{g}, \mathfrak{N}, w \big) < d\big(\tilde{y}, \vect{g}', \mathfrak{N}', w' \big) - d_{\mathcal{V}} \big(\tilde{y}, \vect{g}', \mathfrak{N}', w' \big) \Big\}.
\end{multline*}
Notice that the condition defining $\Xi_0$ is an analytic counterpart to weak optimality.
Finally define
\begin{multline*}
\Xi \coloneq \Big\{\big(\tilde{y}, \vect{g}, \mathfrak{N}, w \big) \in \Xi_0 \st \forall \big(\tilde{y}, \vect{g}', \mathfrak{N}', w' \big)\in \Upsilon,
( \vect{g} \cdot \mathfrak{N}) \tilde{y} \subsetneq ( \vect{g}' \cdot \mathfrak{N}') \tilde{y} \\
\Rightarrow d_{\mathcal{V}} \big(\tilde{y}, \vect{g}, \mathfrak{N}, w \big) > d_{\mathcal{V}} \big(\tilde{y}, \vect{g}', \mathfrak{N}', w' \big)\Big\}.
\end{multline*}
The condition defining $\Xi$ is the analytic analogue of asking that $( \vect{g} \cdot \mathfrak{N}) \tilde{y}$ is the weakly special closure of $\unif^{-1} (\mathcal{V}) \cap \mathfrak{F} \cap ( \vect{g} \cdot \mathfrak{N}) \tilde{y}$.
We remark that both $\Xi_0$ and $\Xi$ are definable sets.

\begin{lemma}
    The set of pairs $\Big\{( \vect{g} \cdot \mathfrak{N}, w) \st \big(\tilde{y}, \vect{g}, \mathfrak{N}, w \big)\in \Xi \text{ for some }\tilde{y}\Big\}$ is finite.
\end{lemma}
\begin{proof}
     The lemma follows in the same way as in \cite[proof of Lemma 8.6]{Gao20}, after replacing Theorem 8.4 there with Theorem \ref{thm:ax-schanuel}: the set is countable, as the $( \vect{g} \cdot \mathfrak{N}) \tilde{y}$ define weakly special subvarieties, and it admits a finite-to-one map from a definable set.
\end{proof}

\begin{lemma}
Let $\tilde{Z} \subseteq \unif^{-1} (\mathcal{V} )$ be Zariski optimal such that $\tilde{Z} \cap \mathfrak{F} \neq \emptyset$. 
Then we have
\[
\tilde{Z}^{\Zar} = ( \vect{g} \cdot \mathfrak{N}) \tilde{y}
\]
for some $\big(\tilde{y}, \vect{g}, \mathfrak{N}, w \big)\in \Xi$.
\end{lemma}
\begin{proof}
We can follow \cite[proof of Lemma 8.7]{Gao20} verbatim, after replacing Theorem 8.4 there with Theorem \ref{thm:ax-schanuel}.
\end{proof}

\begin{proof}[Proof of Theorem \ref{thm:structure-theorem}]
The proof finishes in the same way as \cite[Theorem 8.2]{Gao20}, after replacing Theorem 8.4 there with Theorem \ref{thm:ax-schanuel}: we reduce to the statement of \cite[Theorem 8.8]{Gao20} for the mixed Shimura datum $(\GSp_{2g, t} \ltimes W_{2g, t}, X_{2g, t})$, and the reduction comes verbatim from \cite[Section 8.3]{Gao20}; and the proof of this statement 
\end{proof}

\section{Conclusion}

We first state a lemma that will be useful in the proof of the main result of this section.

\begin{lemma}\label{lem:intersection-fields}
    Suppose that $H$ is a semiabelian variety over an algebraically closed field $L$ of characteristic $0$. Moreover, suppose that $L_1, L_2 \subseteq L$ are algebraically closed subfields and that $H$ is isomorphic to the base change of a semiabelian variety defined over $L_i$ for $i \in \{1,2\}$. Then $H$ is isomorphic to a semiabelian variety defined over the algebraically closed field $L_1 \cap L_2$.
\end{lemma}

\begin{proof}
Let $B$ denote the abelian quotient of $H$. It follows from our hypothesis that $B$ is isogenous to the base change of a principally polarized abelian variety defined over $L_i$ for $i \in \{1,2\}$. Looking at the corresponding points of the (coarse) moduli space of principally polarized abelian varieties of dimension $\dim B$ and using that $L_1$ and $L_2$ are both algebraically closed, we find that both these points have to be defined over $L_1 \cap L_2$. It follows that $B$ is isomorphic to an abelian variety $B_0$ over $L_1 \cap L_2$. Using the Weil-Barsotti formula (see \cite[Chapter VII, Section 16, Theorem 6]{SerreBook1988}, \cite[Section III.18]{Oort1966}, or the appendix to \cite{Moret-Bailly1981}), we find that $H$ corresponds to an $L$-point of some power of $B_0^\dual$. But now our hypothesis implies that this point is defined over $L_1$ as well as over $L_2$ and therefore is an $L_1 \cap L_2$-point and we are done.
\end{proof}

We can now prove the main result of this section.

\begin{thm}\label{thm:fiber}
Let $S$ be a subvariety of $(\mathcal{A}^\dual_g)^{[t]}$ and set $K = \overline{\Qbar(S)}$. Let $G_0$ denote the geometric generic fiber of $\restr{\mathcal{P}^\times_{g, t}}{\mathcal{A}_g \times_{\mathbb{A}_g} S} \to S$ and let $V$ be a subvariety of $G_0$.

There is a finite set $\Sigma$ of positive-dimensional semiabelian subvarieties $H$ of $G_0$ and a finite set $\Sigma'$ of pairs $(q',H')$, where $q' \in G_0(K)$ and $H'$ is a semiabelian subvariety of $G_0$ that contains $\mathbb{G}_m^t$ and is isomorphic to the base change of a semiabelian variety defined over $\Qbar$, as well as a finite union $Z$ of proper subvarieties of $V$ such that for every optimal $W \subseteq V$ one of the following holds:
\begin{enumerate}
\item[(i)] $W$ is contained in $Z$, or
\item[(ii)] there exists $H \in \Sigma$ such that $W$ is contained in some translate of $H$ that is contained in $\langle W \rangle$, or
\item[(iii)] there exists $(q',H') \in \Sigma'$ such that $W \subseteq q' + H'$.
\end{enumerate}
\end{thm}

\begin{proof}
We set $\mathcal{G}_0 = \restr{\mathcal{P}^\times_{g, t}}{\mathcal{A}_g \times_{\mathbb{A}_g} S}$. We can and will assume without loss of generality that $W \neq V$. 
By Proposition \ref{prop:sigma_defect_condition}, the subvariety $W$ is Ribet optimal for $V$ in $G_0$ (see Example \ref{example:sigma-optimality} (ii) for the definition of Ribet optimality).

We spread out $V$ and $W$ to subvarieties $\mathcal{V}$ and $\mathcal{W}$ of $\mathcal{G}_0$. We set $Z$ equal to the union of $V \cap \sigma(V)$ over all $\sigma$ in $\Gal(K/\Qbar(S))$ such that $\sigma(V) \neq V$, it is a proper Zariski closed subset of $V$.

If $W\subseteq Z$, we are done.

Otherwise, we claim that $\mathcal{W}$ is optimal for $\mathcal{V}$ in $\mathcal{P}^\times_{g,t}$. Indeed, suppose that there exists a subvariety $\mathcal{U} \subseteq \mathcal{V}$ such that $\mathcal{W} \subsetneq \mathcal{U}$ and $\delta(\mathcal{U}) \leq \delta(\mathcal{W})$. 
Some irreducible component of $\mathcal{U} \cap G_0$ will contain $W$ and some irreducible component of $\mathcal{U} \cap G_0$ will be contained in $V$. As $W \not\subseteq Z$, this must actually be the same irreducible component, which we shall call $U$. By Lemma \ref{lem:ribet-defect}, the Ribet defect of $U$ is less than or equal to the Ribet defect of $W$, contradicting the Ribet optimality of $W$ for $V$ in $G_0$.

Since the category of connected mixed Shimura varieties is distinguished, it then follows from \cite[Proposition 8.2]{BarroeroDillCategories} that $\mathcal{W}$ is also weakly optimal for $\mathcal{V}$ in $\mathcal{P}^\times_{g, t}$. We can therefore apply Theoren \ref{thm:structure-theorem} and obtain some $(Q,Y^+,N)$ associated with $\mathcal{W}_{\CC}$ out of a finite set.

Let $K'$ be an algebraic closure of $\CC(S)$ so that $K \subseteq K'$.
As in \cite[proof of Theorem 3.1]{BarroeroDillComplex}, we have that $K \cap \CC =\Qbar$ as the transcendence degree of $K'$ over $\CC$ is the same as the transcendence degree of $K$ over $\Qbar$, and all the fields involved are algebraically closed.

We distinguish two cases, depending on whether the kernel of $N \to \GSp_{2g} \ltimes \mathbb{G}_{a,\Q}^{2gt}$ is positive-dimensional or trivial, where $\mathbb{G}_{a,\Q}^{2gt}$ is the vector group associated with $(\mathcal{A}_g^\dual)^{[t]}$.
Notice that such a kernel has to be a connected subgroup, as it is an algebraic subgroup of $\Ga^{2g + t}$.

In the first case, by Proposition \ref{prop:weakly-special-dichotomy} (i), there exists some positive-dimensional semiabelian subvariety $H \subseteq (G_0)_{K'}$ such that the intersection $\langle \mathcal{W}_{\CC} \rangle_{\ws} \cap (G_0)_{K'}$ is a finite union of translates of $H$. Since $\langle \mathcal{W}_{\CC} \rangle_{\ws}$ is defined over $\Qbar$ (cf. \cite[proof of Theorem 9.6]{BarroeroDillCategories}) and $(G_0)_{K'}$ is the base change of a variety defined over $K$, their intersection and therefore also every component of that intersection is defined over $K$. Hence, also $H$ and the corresponding translates of $H$ are all defined over $K$.
Therefore, the subvariety $W$ is contained in some translate of $H$ that is contained in $\langle W \rangle$ and we are done.

If, on the other hand, the kernel of $N \to \GSp_{2g} \ltimes \mathbb{G}_{a,\Q}^{2gt}$ is trivial, then we can apply Proposition \ref{prop:weakly-special-dichotomy} (ii). Again, since $\langle \mathcal{W}_{\CC} \rangle_{\ws}$ is defined over $\Qbar$, we obtain a finite union of translates of a semiabelian subvariety $H'$ defined over $K$ by points in $G_0(K)$. Finally, since $H'$ is isomorphic both to the base change of a semiabelian variety over $K$ as well as to the base change of a semiabelian variety over $\CC$, we can apply Lemma \ref{lem:intersection-fields} to deduce that $H'$ must in fact be isomorphic to the base change of a semiabelian variety over $K \cap \CC = \Qbar$. We conclude that we are in case (iii).
\end{proof}

We can now conclude the proof of Theorem \ref{thm:mainthm}. We have already established in Section \ref{sec:field-shrinking} that it suffices to prove that $\ZP(G_0,m)$ holds. Let $V \subseteq G_0$ denote a subvariety of dimension at most $m$. By induction on $\dim G_0 + m$, we may assume that $\dim V = m$ and it suffices to show that the union of all proper optimal subvarieties $W$ for $V$ of defect at most $d$ is not Zariski dense in $V$.

So let $W \subsetneq V$ be optimal for $V$ of defect at most $d$. We apply Theorem \ref{thm:fiber} to $W$. In case (i), we have that $W \subseteq Z$ and we are done.

In case (ii), we denote by $f: V \to G_0/H$ the restriction of the quotient morphism. By \cite[Lemma 2.5]{BarroeroDillComplex}, there exists $V_0 \subseteq V$ open and dense such that $f(V_0)$ is open and dense in the Zariski closure of $f(V)$ and $f|{V_0}: V_0 \to f(V_0)$ is smooth. If $W \subseteq V \backslash V_0$, we are once again done.

Otherwise, we denote by $W'$ and $V'$ the Zariski closures of the images in $G_0/H$ of $W$ and $V$ respectively. By \cite[Lemma 8.3 (1)]{BarroeroDillCategories}, the subvariety $W'$ is optimal for $V'$ in $G_0/H$ of defect at most $d$. We are once more done by induction since $H$ is positive-dimensional.

In case (iii), if $V \not\subseteq q' + H'$, we are done.

Otherwise, we use the notion of $q'$-special subvarieties of $G_0$ that was introduced in Example \ref{example:sigma-optimality} (i). By Proposition \ref{prop:sigma_defect_condition}, $W$ is $q'$-optimal for $V$ in $G_0$. Translating by $q'$ obviously sends $q'$-special subvarieties to $q'$-special subvarieties and therefore also $W-q'$ is $q'$-optimal for $V-q'$ in $G_0$. We also have the notion of $q'$-special subvarieties of $H'$ and one can check that a subvariety of $H' \subseteq G_0$ is $q'$-special as a subvariety of $H'$ if and only if it is $q'$-special as a subvariety of $G_0$. It follows that $W-q'$ is $q'$-optimal for $V-q'$ in $H'$. It follows from the definition of a $q'$-special subvariety that, for every subvariety $X$ of $V-q'$, the $q'$-defect of $X$ is equal to the usual defect of $X \times \{q'\}$ minus the defect of $\{q'\}$. Setting $W' = W-q'$ and $V' = V-q'$, we deduce that $W' \times \{q'\}$ is optimal for $V' \times \{q'\}$ in $H' \times G_0$.

Let $G_1$ denote the semiabelian subvariety of $G_0$ such that $\langle \{q'\} \rangle$ is a translate of $G_1$ by a torsion point. If $G_2$ and $G_3$ are algebraic subgroups of $G_1$ such that $G_1/G_2$ and $G_1/G_3$ are both isomorphic to base changes of semiabelian varieties over $\Qbar$, then the same holds for $G_1/(G_2 \cap G_3)$ since that semiabelian variety is isomorphic to a semiabelian subvariety of $G_1/G_2 \times G_1/G_3$ and all of these are defined over $\Qbar$ since they all contain a Zariski dense set of torsion points, which are defined over $\Qbar$. By Noetherianity, there exists an algebraic subgroup $G_{\mathrm{trans}}$ of $G_1$ such that $G_1/G_{\mathrm{trans}}$ is isomorphic to the base change of a semiabelian variety over $\Qbar$ and $G_{\mathrm{trans}}$ is minimal with this property with respect to inclusion.

We now consider the torsion coset
\[\langle W' \times \{q'\} \rangle \subseteq H' \times G_0.\]
It is the translate of some semiabelian subvariety $G_{W'}$ of $H' \times G_0$ by some torsion point $t_{W'}$. We denote by $\pi_1$ and $\pi_2$ the two projections $\pi_1: H' \times G_0 \to H'$ and $\pi_2: H' \times G_0 \to G_0$. It is clear that $\pi_2(G_{W'}) = G_1$ is independent of $W'$. It follows from Goursat's lemma that $G_1/\pi_2(\ker(\pi_1|_{G_{W'}}))$ is isomorphic to $\pi_1(G_{W'})/\pi_1(\ker(\pi_2|_{G_{W'}}))$ and hence is isomorphic to the base change of a semiabelian variety over $\Qbar$. We deduce that $\pi_2(\ker(\pi_1|_{G_{W'}}))$ always contains $G_{\mathrm{trans}}$.

We can therefore apply \cite[Lemma 8.3 (1)]{BarroeroDillCategories} to the product of $\id_{H'}$ with the quotient homomorphism $\pi: G_0 \to G_0/G_{\mathrm{trans}}$ and deduce that $W' \times \{\pi(q')\}$ is optimal for $V' \times \{\pi(q')\}$ in $H' \times G_0/G_{\mathrm{trans}}$. Moreover, if $t_{q'} \in G_0(K)$ is the torsion point such that $\langle \{q'\} \rangle = t_{q'} + G_1$, then $W' \times \{\pi(q'-t_{q'})\}$ is optimal for $V' \times \{\pi(q'-t_{q'})\}$ in $H' \times H_1$, where $H_1 = G_1/G_{\mathrm{trans}}$ is isomorphic to the base change of a semiabelian variety over $\Qbar$.

Since $H'$ and $H_1$ are isomorphic to semiabelian varieties defined over $\Qbar$, we know that $\ZP(H' \times H_1,m)$ holds by our hypothesis together with \cite[Theorem 10.7]{BarroeroDillCategories}. It follows that $W'$ is contained in a proper Zariski closed subset of $V'$ and therefore the same holds for $W$ in $V$.

\section*{AI disclosure}
The alternative proof of Proposition \ref{prop:analytic_vs_algebraic} that we sketched has been suggested to us by DeepSeek running inside Open Math OS.

\section*{Acknowledgments}

Both authors thank the Swiss National Science Foundation for support as part of the project ``Atypical and typical intersections in semiabelian varieties'' with grant no. 10006332.
The second-named author is part of the INdAM group GNSAGA. Both authors equally thank the SAIR foundation for its Open Math Model initiative, through which we had access to Open Math OS.

\bibliographystyle{alpha-abbr}
\bibliography{Bibliography} 

\end{document}